\documentclass[11pt,twoside,reqno,a4paper,makeidx]{amsart}
 \usepackage{amsmath}
 \usepackage{amsthm}
 \usepackage{amsopn}
\usepackage{mathtools}
 \usepackage{a4wide}
 \usepackage{color}
 \usepackage{times}
 \usepackage[numbers,sort&compress]{natbib}
\usepackage[shortlabels]{enumitem}
\usepackage[mathscr]{eucal}
\usepackage[pagebackref, colorlinks, hyperindex,
   linkcolor=red, citecolor=blue, urlcolor=blue, hypertexnames=true,
   pdftitle={On unital contractive representations of logmodular
     algebras}, pdfauthor={Michael Dritschel, Michael T. Jury, Scott
     McCullough}]{hyperref}
 \usepackage{ifpdf}
\makeindex
\thanks{MJ partially supported by NSF grant DMS-2554939}
\begin{document}

\newcommand{\D}{\mathbb D}
\newcommand{\T}{\mathbb T}
\newcommand{\C}{\mathbb C}
\newcommand{\R}{\mathbb R}
\newcommand{\cA}{\mathcal A}
\newcommand{\cB}{\mathcal B}
\newcommand{\cP}{\mathcal P}
\newcommand{\BH}{B(\mathcal H)}
\newcommand{\Hinf}{H^\infty(\mathbb D)}
\newcommand{\norm}[1]{\left\lVert#1\right\rVert}
\newtheorem{theorem}{Theorem} 
\newtheorem{lemma}[theorem]{Lemma}
\newtheorem{proposition}[theorem]{Proposition}
\newtheorem{corollary}[theorem]{Corollary} \theoremstyle{definition}
\newtheorem{definition}[theorem]{Definition} \theoremstyle{remark}
\newtheorem{remark}[theorem]{Remark}
\theoremstyle{definition}\newtheorem{example}[theorem]{Example}

 \numberwithin{theorem}{section}

\title[Contractive implies completely so]{Contractive representations of commutative logmodular algebras are completely contractive}

\author[M.~A.~Dritschel]{Michael A.~Dritschel}
\address{School of Mathematics, Statistics, \& Physics, Newcastle
  University, Newcastle upon Tyne, NE1 7RU, United Kingdom}

\email{michael.dritschel@newcastle.ac.uk}

\author[M.~Jury]{Michael T. Jury}

\address{Department of Mathematics, University of Florida, Box 118105,
  Gainesville, FL 32611-8105, USA}

\email{mjury@ufl.edu}

\author[S.~A.~McCullough]{Scott McCullough}

\address{Department of Mathematics, University of Florida, Box 118105,
  Gainesville, FL 32611-8105, USA}

\email{sam@ufl.edu}



\date{\today}

\begin{abstract}
  Every unital contractive homomorphism of a logmodular subalgebra $\cA$ of a $C^*$-algebra $\cB$ into $\BH$
  extends to a unital positive map on $\cB.$ Consequently, when  $\cB$ is commutative, every unital
  contractive homomorphism of $\cA$ is completely contractive. In particular, every unital
  contractive representation of $H^\infty(\D)$ is completely contractive.   These results 
   establish the existence of positive extensions under
  contractivity alone, whereas Foia\c{s}--Suciu  in the commutative case and
  Paulsen--Raghupathi in the non-commutative case assumed $R_2$- and $C_2$-contractivity,
  a condition stronger than contractive, but weaker than $2$-contractive. 
  On the other hand, the additional Schwarz inequalities and uniqueness of
  Paulsen--Raghupathi are not obtained. 
\end{abstract}

%Arxiv abstract
 % Every unital contractive homomorphism of a logmodular subalgebra A  of a C-star algebra B into bounded operators on Hilbert space  extends to a unital positive linear map on B. Consequently, when  B is commutative, every unital contractive homomorphism of A is completely contractive. In particular, every unital contractive representation of the uniform algebra of bounded analytic functions on the unit disc  is completely contractive.   These results establish the existence of positive extensions under contractivity alone, whereas Foia\c{s}--Suciu  in the commutative case and Paulsen--Raghupathi in the non-commutative case assumed a condition stronger than contractive, but weaker than 2-contractive.   On the other hand, the additional Schwarz inequalities and uniqueness of Paulsen--Raghupathi are not obtained. 
%End Arxiv abstract

\maketitle

\section{Introduction}
\label{sec:motivation}

It has long been known that unital contractive representations of the
disk algebra $A(\mathbb D)$ (that is, the complex functions on the
open unit disk $\mathbb D$ which are holomorphic on $\mathbb D$ and
extend continuously to its boundary, the unit circle $\mathbb T$) are completely
contractive.  This means that if $\pi$ is a unital representation for
which $\|\pi(f)\| \leq \|f\|_\infty$, for all $f\in A(\mathbb D)$, the
latter norm being the supremum norm on $\overline{\mathbb D}$, then
the same holds for any matrix $F$ with entries from $A(\mathbb D)$,
with $\pi$ applied entrywise.  A standard proof uses the Sz.-Nagy
dilation theorem~\cite{SzN}, stating that when $\pi(z) = T$ a
contraction on a Hilbert space $\mathcal H$, there is a unitary $U$ on
a Hilbert space 
$\mathcal K \supseteq \mathcal H$ such that $f(T)$, $f$ a polynomial,
is the compression of $f(U)$ to $\mathcal H$.  The result has various
proofs, including through the Stinespring dilation theorem (see, for
example, \cite[p.~47]{Pau}), which uses that a unital contractive $\pi$ on $A(\D)$
extends to a positive map on the commutative $C^*$-algebra of continuous
functions on $\mathbb T$, and such maps are completely positive
\cite[Theorem~3.11]{Pau}, meaning that $\pi$ is easily seen to be
completely contractive.

A natural question then is, for the algebra $H^\infty(\mathbb D)$ of
bounded holomorphic functions on $\mathbb D$, identified with their
almost-everywhere radial boundary values on $\mathbb T$, are all unital contractive representations
also completely contractive?  More generally, one might consider a
logmodular algebra $\mathcal A$; that is, an algebra in which the set
of elements $a^* a$, $a$ invertible, is dense in the set of positive
invertibles of the ambient $C^*$-algebra $\mathcal B$.  The algebra $H^\infty(\mathbb D)$ is a
prime example of a commutative logmodular algebra.

The main result of this article is the following theorem. Definitions appear
in Section~\ref{sec:setting}.

\begin{theorem}\label{thm:main}
  If $\cA\subseteq\cB$ is  logmodular and $\pi\colon\cA\to\BH$ a
  unital contractive homomorphism, then there is a unital positive linear
  map $\Phi\colon\cB\to\BH$ with $\Phi(a)=\pi(a)$ and
  $\Phi(a^*)=\pi(a)^*$ for all $a\in\cA$.
\end{theorem}

\index{complete contractivity} \index{complete positivity}
\begin{corollary}\label{cor:comm}
  If $\cB$ is commutative, then every unital contractive representation of
  a logmodular $\cA\subseteq\cB$ is completely contractive. 
  \end{corollary}
  
  Corollary~\ref{cor:comm} applies to logmodular uniform algebras such as $H^\infty(\D)$.

\begin{proof}
  A positive map on a commutative $C^*$-algebra is completely positive
  (Stinespring~\cite{St}).  A unital completely positive map is
  completely contractive, and so is its restriction $\pi$ to $\cA$.
\end{proof}

Some related background and partial results were known:
\begin{enumerate} \itemsep=6pt 
\item\label{it:intro-weakstar} Weak-$*$-continuous unital contractive representations of
  $\Hinf$ are completely contractive.
  So if $\pi(f)=f(T)$ for an absolutely continuous contraction $T$,
  and $\pi^{(n)}(F)$ is the $n$-fold ampliation of $\pi$ to
  $M_n(\mathcal A)$, then $\pi^{(n)}(F)$ is the weak-$*$-limit of
  $\pi^{(n)}(F_r)$ as $r\to 1$, where
  $\norm{\pi^{(n)}(F_r)}\le\norm{F_r}_\infty\le\norm F_\infty$
   and $F_r(z)=F(rz)$ for $0<r<1.$
\item\label{it:intro-spectral-radius} The case where \textbf{$\norm{\pi(z)}<1$} (or, by the same
  argument, spectral radius $r(\pi(z))<1$).  Here, set $T=\pi(z)$,
  take $p_N$ to be the Taylor polynomial of $f$ through degree $N-1$,
  and write $f-p_N=z^Ng_N$ with
  $\norm{g_N}_\infty=O(\log N)\norm{f}_\infty$.  Then
  $\norm{\pi(f)-p_N(T)}\le\norm{T^N}\norm{g_N}_\infty\to0$, so $\pi$
  is the holomorphic functional calculus of $T$, which is completely
  contractive.
\item\label{it:intro-logmodularity} The noncommutative operator-algebraic notion of logmodularity given below was introduced by Blecher and Labuschagne~\cite{BL}.
  See also \cite{Ju}.
\item\label{it:intro-two-contractive} Foia\c{s}
  and Suciu~\cite{FS} proved that a unital representation of $\Hinf$
   that is {\it $R_2$- and $C_2$-contractive} -- contractive on two-entry rows  and  two-entry columns, 
  a condition implied by $2$-contractivity --   extends to a
  positive map on the enveloping $C^*$-algebra (much as in the case of
  the disk algebra), and hence is completely contractive.
  More generally, they proved that such representations
  of logmodular uniform algebras are completely contractive.  So the
  question being considered here reduces to whether contractive
  implies $R_2$- and $C_2$-contractive.
  
  Paulsen and Raghupathi~\cite[Theorem~4.6]{PR} show that the $R_2$- and $C_2$-contractivity conditions
  suffice to conclude that a unital representation of a noncommutative logmodular algebra
  extends to a positive map.
    \end{enumerate}

One is led to wonder why the disk algebra argument will not work for
$\Hinf$.  There are several reasons.  A contractive $\pi$ need not be
determined by $T=\pi(z)$.  It can happen, for example, that distinct characters
(that is, one-dimensional representations) in the same boundary fibre
of the maximal ideal space of $\Hinf$ send $z$ to the same
unimodular scalar.  In particular, polynomials are
not norm-dense in $\Hinf$.  Furthermore, the density argument starting from the
positive map $f+\bar g\mapsto\pi(f)+\pi(g)^*$ on
$\cA+\cA^*\subseteq C(X)$ does not apply,
since $\Hinf$ is not Dirichlet on its Shilov boundary.

For uniform algebras in general, contractive need not imply completely
contractive: Parrott's representation of $A(\D^3)$ is a
counterexample~\cite{Par}.  While Agler proved a positive result for
the annulus~\cite{Ag} (see also, Dritschel, Jury,
McCullough~\cite{DJM}), Agler, Harland and Raphael~\cite{AHR} and
Dritschel and McCullough~\cite{DM} showed it fails for triply
connected domains, Pickering~\cite{Pick} for multiply connected
domains with at least two holes, analytic boundary, and hyperelliptic
Schottky double, and moreover that
finite-dimensional counterexamples exist.  For many constrained
algebras  contractive does not imply completely so (\cite{DJM} and~\cite{DU}).  These papers
dealt with the problem of rational dilation, but a theorem of
Arveson~\cite{Ar} (see also~\cite[Corollary~7.8]{Pau}) implies that
for these algebras the two problems are equivalent.

Further positive cases include the bidisc algebra $A(\D^2)$, by
And\^o's theorem~\cite{An}, and the algebra $A(\mathbb G)$ of
functions continuous on $\overline{\mathbb G}$ and holomorphic on
the symmetrized bidisc
\begin{equation*}
  \mathbb G=\{(z+w,zw):z,w\in\D\},
\end{equation*}
by Agler and Young~\cite{AY00,AY}.  
Dritschel, Jury and McCullough~\cite[Theorem~6.6]{DJM} prove the
same conclusion for the algebra of functions continuous on
\begin{equation*}
  V=\{(z,w)\in\overline{\D}^{\,2}:z^2=w^2\}
\end{equation*}
and holomorphic on the interior of each of its two discs.
\index{union of two discs}

Every unital contractive homomorphism from a commutative unital
operator algebra into $M_2$ is completely contractive
\cite[Theorem~4.1]{Meyer}.
\index{two-dimensional representation}

The remainder of this paper is organized as follows. Definitions
and examples of logmodular algebras appear in Section~\ref{sec:setting}.
Section~\ref{sec:op-mod} introduces and develops basic properties
of the operator modulus map, a key technical tool. This map is used,
in Section~\ref{sec:local},
to construct approximating positive linear maps on finite-dimensional
subspaces of the real vector space of self-adjoint elements of $\cB.$
The proof of Theorem~\ref{thm:main} concludes in Section~\ref{sec:proof-main}.
The commutative case has a simpler direct proof that is outlined in Section~\ref{sec:commutative-direct-proof}.
Section~\ref{sec:remarks} contains closing remarks. 
The proofs were generated by AI. Details are given in Section~\ref{sec:ai-discl-stat}.

\section{Logmodular algebras}
\label{sec:setting}

Throughout, $\cB$ is a unital $C^*$-algebra and $\cA\subseteq\cB$ is a
norm-closed subalgebra containing $1$.  \index{notation!A@$\cA$
  (represented algebra)} \index{notation!B@$\cB$ (ambient algebra)}
\index{notation!Bsa@$\cB_{\mathrm{sa}}$ (self-adjoint part)}
\index{self-adjoint part} The real subspace of self-adjoint elements of $\cB$ is denoted
\begin{equation*}
  \cB_{\mathrm{sa}}=\{P\in\cB:P=P^*\}.
\end{equation*}
\index{Loewner order} \index{positive invertible cone}
\index{notation!order@$\succeq,\succ$ (Loewner order)}
\index{notation!Bpositive@$\cB_+^{-1}$ (positive invertible cone)} We
write $P\succeq P'$ when $P-P'$ is positive semidefinite, and $P\succ P'$ when
$P-P'$ is positive semidefinite and invertible.  The symbols $\preceq$ and $\prec$
denote the reverse inequalities.  Thus the positive invertible cone is
\begin{equation*}
  \cB_+^{-1}=\{P\in\cB_{\mathrm{sa}}:P\succ0\}.
\end{equation*}
In order comparisons and sums with self-adjoint elements, real scalars
denote the corresponding scalar multiples of the identity. 
For a Hilbert space $\mathcal H$ we write $\BH$ for the algebra of
bounded linear operators on $\mathcal H$ and $\BH_+$ for its
positive cone.  \index{invertible elements}
\index{notation!Ainverse@$\cA^{-1}$ (invertible elements)}
\index{notation!BH@$B(\mathcal H)$ (bounded operators)} The invertible
elements of $\cA$ form the group
\begin{equation*}
  \cA^{-1}=\{a\in\cA:a\text{ is invertible in }\cA\}.
\end{equation*}
\index{operator modulus!factorized moduli} \index{notation!P@$\cP$
  (factorized positive elements)}
 Put
\begin{equation}\label{d:P}
  \cP=\{a^*a:a\in\cA^{-1}\}\subseteq\cB_+^{-1}.
\end{equation}

\begin{definition}
  \label{def:logmodular}
  \index{logmodular algebra} \index{logmodularity} $\cA$ is
  \emph{logmodular} in $\cB$ if $\cP$ is norm-dense in $\cB_+^{-1}$.
\qed \end{definition}

Definition~\ref{def:logmodular} is given in \cite{BL}.  It does not require commutativity of $\cB.$
In the commutative case, where $\cB=C(X)$,  it is equivalent to the classical definition. Namely, the algebra $\cA$ is logmodular in $\C(X)$ if and only if 
$\{\log|a|:a\in\cA^{-1}\}$ is dense in $C_\R(X)$, the space of real-valued continuous functions on $X.$

\begin{example}\rm 
\index{outer
  factorization} \index{notation!Hinfty@$H^\infty(\D)$}
\index{notation!Linfty@$L^\infty(\T)$}
The algebra
$H^\infty(\D)$ of bounded analytic functions on the unit disc $\D$, viewed as a subalgebra of the $C^*$-algebra  $L^\infty(\T)$,
is logmodular, since every positive invertible
$w\in L^\infty(\T)$ equals $|h|^2$ for an invertible outer function $h$. 

Dirichlet algebras, such as \index{Dirichlet algebra} \index{uniform algebra} \index{Cholesky
  factorization} the disk algebra $A(\D)\subseteq C(\T)$, and more
generally (commutative) logmodular uniform algebras, and the
upper-triangular matrices in $M_n$ (via the Cholesky factorization) are also examples.
\qed
\end{example}

\index{contractive representation} \index{unital homomorphism}
\index{notation!pi@$\pi$ (contractive representation)} A complex-linear unital homomorphism
$\pi\colon\cA\to\BH$  is \emph{contractive} if $\norm{\pi(a)}\le\norm a$ for all
$a\in\cA$, where $\norm a$ is the norm of $\cB$. It is
\emph{completely contractive} if the $n$-fold ampliation $\pi^{(n)}$
of $\pi$ to $M_n(\cA)$ (i.e., the application of $\pi$ entrywise) is a
contractive map for all $n$.  

\section{The operator modulus map}
\label{sec:op-mod}

\index{unitary preservation}
\begin{lemma}\label{lem:unitary}\label{def:Q}
  Suppose $\pi:\cA\to\BH$ is a unital contractive representation.
  \begin{enumerate}[(a),ref=\alph*]
  \item\label{it:modulus-unitary} If $w\in\cA^{-1}$ and $w^*w=1$,
    then $\pi(w)$ is unitary.
  \item\label{it:modulus-well-defined} If $a,b\in\cA^{-1}$ and
    $a^*a=b^*b$, then
    \begin{equation*}
      \pi(a)^*\pi(a)=\pi(b)^*\pi(b).
    \end{equation*}
  \end{enumerate}
\end{lemma}

\begin{proof}
  For item~\eqref{it:modulus-unitary}, since $w^{-1}=w^*$, we have
  $\norm w=\norm{w^{-1}}=1$ and
  $\pi(w)^{-1}=\pi(w^{-1})$.  Contractivity therefore gives, for
  $x\in\mathcal H$,
  \begin{equation*}
    \norm{\pi(w)x}\le\norm x
    =\norm{\pi(w)^{-1}\pi(w)x}\le\norm{\pi(w)x}.
  \end{equation*}
  Thus $\pi(w)$ is an invertible isometry, hence unitary.

  For item~\eqref{it:modulus-well-defined}, put $w=ab^{-1}$.  Then
  \begin{equation*}
    w^*w=b^{-*}a^*ab^{-1}=b^{-*}b^*bb^{-1}=1.
  \end{equation*}
  By item~\eqref{it:modulus-unitary}, $\pi(w)$ is unitary.  Since
  $a=wb$, it follows that
  \begin{equation*}
    \pi(a)^*\pi(a)
    =\pi(b)^*\pi(w)^*\pi(w)\pi(b)
    =\pi(b)^*\pi(b). \qedhere
  \end{equation*}
\end{proof}

Lemma~\ref{def:Q}, item~\eqref{it:modulus-well-defined}, allows us to define the \emph{operator
  modulus map} \index{operator modulus!map
  $Q$} \index{notation!Q@$Q$ (operator modulus map)} 
\begin{equation}\label{d:Q}
  Q\colon\cP\longrightarrow\BH_+,
  \qquad Q(a^*a)=\pi(a)^*\pi(a).
\end{equation}
Its properties are collected in the next lemma.

\begin{lemma}\label{lem:Qdef}
  The map $Q$ defined in~\eqref{d:Q} has the following properties.
  For $P,P'\in\cP$, a scalar $s>0$, a scalar $\delta\ge0$, and $c\in\cA^{-1}$:
  \begin{enumerate}[(a),ref=\alph*] \itemsep=6pt
    \index{positive homogeneity}
  \item\label{it:Q-homogeneous}(homogeneity) $Q(1)=I$ and $Q(sP)=sQ(P)$;
  \item\label{it:Q-bounds}(boundedness)
    $\norm{P^{-1}}^{-1}\preceq Q(P)\preceq\norm P$;
    \index{order-preserving map}
  \item\label{it:Q-monotone}(monotonicity) If $P\preceq P'$, then
    $Q(P)\preceq Q(P')$; \index{congruence covariance}
  \item\label{it:Q-covariance}(covariance) $c^*Pc\in\cP$, and
    $Q(c^*Pc)=\pi(c)^*Q(P)\pi(c)$;
  \item\label{it:Q-relative}(order boundedness) If
    $e^{-\delta}P'\preceq P\preceq e^\delta P'$, then
    \begin{equation*}
      e^{-\delta}Q(P')\preceq Q(P)\preceq e^\delta Q(P')
      \quad \text{and} \quad
      \norm{Q(P)-Q(P')}\le(e^\delta-1)\norm{Q(P')}.
    \end{equation*}
  \end{enumerate}
\end{lemma}

\begin{proof}
  Item~\eqref{it:Q-homogeneous} is clear from the definition of $Q$. 
  To prove item~\eqref{it:Q-bounds}, write $P=a^*a$ with $a\in\cA^{-1}$. Since $\pi$ is contractive by hypothesis, we obtain the upper bound
  \begin{equation*}
  \norm{Q(P)} =  \norm{\pi(a)}^2\le\norm a^2=\norm P;
  \end{equation*}
  and similarly the lower bound follows from the estimate
  \begin{align*}
    \norm{Q(P)^{-1}} =  \norm{\pi(a)^{-1}}^2
    &=\norm{\pi(a^{-1})}^2\\
    &\le\norm{a^{-1}}^2
      =\norm{a^{-1}a^{-1\,*}}
      =\norm{P^{-1}}.
  \end{align*}
For item~\eqref{it:Q-monotone}, suppose that $a^*a\preceq b^*b$.
  Then
  \begin{equation*}
    (ab^{-1})^*(ab^{-1})=b^{-1\,*}a^*ab^{-1}\preceq1,
  \end{equation*}
  and hence $\norm{\pi(ab^{-1})}\le1$.  Since
  $\pi(a)=\pi(ab^{-1})\pi(b)$, it follows that
  \begin{align*}
    Q(a^*a)
    &=\pi(b)^*\pi(ab^{-1})^*\pi(ab^{-1})\pi(b)\\
    &\preceq\pi(b)^*\pi(b)=Q(b^*b).
  \end{align*}
  Item~\eqref{it:Q-covariance} follows from the definition of $Q$, noting that 
  \begin{equation*}
    c^*a^*ac=(ac)^*(ac),\qquad ac\in\cA^{-1}.
  \end{equation*}
  Finally, items~\eqref{it:Q-homogeneous} and~\eqref{it:Q-monotone}
  give the first statement in item~\eqref{it:Q-relative}.  Moreover, applying $Q$ to the assumed
  inequalities and subtracting 
  $Q(P')$ yields
  \begin{equation*}
    -(1-e^{-\delta})Q(P')
    \preceq Q(P)-Q(P')
    \preceq(e^\delta-1)Q(P').
  \end{equation*}
  Since $1-e^{-\delta}\le e^\delta-1$ and $Q(P')\preceq\norm{Q(P')}$,
  the norm estimate follows.
\end{proof}

\index{operator modulus!continuous extension} \index{norm continuity}
\begin{lemma}\label{lem:Qext}
  The map $Q$ has the following extension properties.
  \begin{enumerate}[(a),ref=\alph*] \itemsep=6pt
  \item\label{it:Qext-extension} $Q$ extends uniquely to a norm-continuous map
    $Q\colon\cB_+^{-1}\to\BH_+$.  All the identities and inequalities in
    Lemma~\ref{lem:Qdef},
    items~\eqref{it:Q-homogeneous}--\eqref{it:Q-relative}, hold for
    $P,P'\in\cB_+^{-1}$ and $c\in\cA^{-1}$.  In
    item~\eqref{it:Q-covariance}, the element $c^*Pc$ now belongs to
    $\cB_+^{-1}$.
  \item\label{it:Qext-band} For scalars $0<\gamma<\Gamma$, and elements $P, P' \in \cB_+^{-1}$ with
    $\gamma\preceq P,P'\preceq\Gamma$, set
    $\eta=\norm{P-P'}$ and $\delta=\log(1+\eta/\gamma)$.  Then
    \begin{equation}\label{eq:Q-band-comparison}
      e^{-\delta}P'\preceq P\preceq e^\delta P',
    \end{equation}
    and
    \begin{equation}\label{eq:Q-band-Lipschitz}
      \norm{Q(P)-Q(P')}
      \le\frac{\eta}{\gamma}\norm{Q(P')}
      \le\frac{\Gamma}{\gamma}\norm{P-P'}.
    \end{equation}
  \end{enumerate}
\end{lemma}

\begin{proof}
  To construct the extension of $Q$, we first obtain a Lipschitz estimate. Fix scalars $0<\gamma<\Gamma$.  Suppose that $P,P'\in\cP$ satisfy
  \begin{equation*}
    \gamma\preceq P,P'\preceq\Gamma.
     \end{equation*}
   Setting $\eta=\norm{P-P'}$, we have 
   \begin{align*}
    P&\preceq P'+\eta
       \preceq(1+\eta/\gamma)P',\\
    P'&\preceq P+\eta
        \preceq(1+\eta/\gamma)P.
  \end{align*}
  Therefore, with $\delta=\log(1+\eta/\gamma)$,
  \begin{equation*}
    e^{-\delta}P'\preceq P\preceq e^\delta P'.
  \end{equation*}
  Applying Lemma~\ref{lem:Qdef}, items~\eqref{it:Q-relative}
  and~\eqref{it:Q-bounds}, gives
  \begin{align*}
    \norm{Q(P)-Q(P')}
    &\le(e^\delta-1)\norm{Q(P')}\\
    &\le\frac{\Gamma}{\gamma}\eta
      =\frac{\Gamma}{\gamma}\norm{P-P'}.
  \end{align*}
  \index{Lipschitz continuity} \index{positive band} Thus $Q$ is
  Lipschitz on bands of the form $0\prec c \preceq P \preceq C.$ 

  Now let $P\in\cB_+^{-1}$ and choose $0<\gamma<\Gamma$ such that
  $\gamma\preceq P\preceq\Gamma$.  If $R\in\cP$ and
  $\norm{R-P}<\gamma/2$, then
  \begin{equation}
  \label{e:larger-band}
    \frac{\gamma}{2}\preceq R\preceq\frac32\Gamma.
  \end{equation}
  By logmodularity, $\cP$ is dense in $\cB_+^{-1}$.
  The preceding Lipschitz estimate shows that $Q$ is uniformly
  continuous on the intersection of $\cP$ with the larger band
  in~\eqref{e:larger-band}.  Since $\BH_+$ is complete, the standard
  extension theorem for uniformly continuous maps gives a unique
  continuous extension to the norm closure of this intersection,
  which contains a neighborhood of $P$ in $\cB_+^{-1}$.  These local
  extensions agree on overlapping neighborhoods by density of $\cP$,
  and hence define the unique norm-continuous extension to
  $\cB_+^{-1}$.  The same estimate passes to the limit, so the
  extension is locally Lipschitz.

  The identities in items~\eqref{it:Q-homogeneous}
  and~\eqref{it:Q-covariance} pass to the extension by continuity.
  For the latter, if $P_n\to P$ in $\cP$, then
  \begin{equation*}
    c^*P_nc\longrightarrow c^*Pc,\qquad
    Q(c^*P_nc)=\pi(c)^*Q(P_n)\pi(c),
  \end{equation*}
  and $c^*Pc$ is positive invertible because $c$ is invertible.  The
  bounds in item~\eqref{it:Q-bounds} pass to the limit as well, since
  inversion is norm-continuous on the invertible elements.

  To prove item~\eqref{it:Q-monotone} for the extension, suppose that
  $P\preceq P'$ and choose $P_n,P_n'\in\cP$ with $P_n\to P$ and
  $P_n'\to P'$.  Put
  \begin{equation*}
    \alpha_n=\norm{P_n-P}+\norm{P_n'-P'}.
  \end{equation*}
  For some $\gamma'>0$, we have $P_n'\succeq\gamma'$ for all
  sufficiently large $n$.  For such $n$,
  \begin{align*}
    P_n
    &\preceq P+\norm{P_n-P}\\
    &\preceq P'+\norm{P_n-P}\\
    &\preceq P_n'+\alpha_n\\
    &\preceq(1+\alpha_n/\gamma')P_n'.
  \end{align*}
  Lemma~\ref{lem:Qdef}, items~\eqref{it:Q-homogeneous}
  and~\eqref{it:Q-monotone}, now implies
  \begin{equation*}
    Q(P_n)\preceq(1+\alpha_n/\gamma')Q(P_n').
  \end{equation*}
  Passing to the limit gives
  $Q(P)\preceq Q(P')$, since the positive cone is norm-closed.

  Finally, the order bounds in item~\eqref{it:Q-relative} follow from
  the extended homogeneity and monotonicity in
  items~\eqref{it:Q-homogeneous} and~\eqref{it:Q-monotone},  exactly as in the proof of
  Lemma~\ref{lem:Qdef}.
  The corresponding norm estimate follows from these order bounds
  exactly as in that proof.    For arbitrary $P,P'\in\cB_+^{-1}$ in the
  stated positive band, the two elementary order comparisons at the
  beginning of this proof remain valid.  Applying the extended
  homogeneity, monotonicity and order boundedness in
  items~\eqref{it:Q-homogeneous}, \eqref{it:Q-monotone}
  and~\eqref{it:Q-relative} gives \eqref{eq:Q-band-comparison}
  and \eqref{eq:Q-band-Lipschitz}.
\end{proof}

\section{Local positive maps}
\label{sec:local}
\index{finite-dimensional subspace} \index{notation!V@$V$
  (finite-dimensional subspace)} Fix a finite-dimensional real
subspace $V\subseteq\cB_{\mathrm{sa}}$ containing $1$, equipped with
the norm inherited from $\cB$.  \index{Lebesgue measure}
\index{notation!dy@$dy$ (Lebesgue measure)} \index{smoothing kernel}
\index{mollifier} \index{notation!varphiepsilon@$\varphi_\varepsilon$
  (smoothing kernel)} Choose a real basis of $V,$ 
   use it to identify $V$ with Euclidean space, and let $dy$ denote
the resulting Lebesgue measure.  Let $0<\varepsilon<\frac14$, and
fix a nonnegative function $\varphi_\varepsilon\in C_c^\infty(V)$ such
that
\begin{equation*}
  \int_V\varphi_\varepsilon(y)\,dy=1,
  \qquad \operatorname{supp}\varphi_\varepsilon
  \subseteq\{y\in V:\norm y<\varepsilon\}.
\end{equation*}

\index{smoothing!operator modulus map} \index{notation!U@$U$
  (neighborhood of $1$)} \index{notation!F@$F$ (smoothed modulus map)}
Let
\begin{equation*}
  U=\{x\in V:\norm{x-1}<\tfrac14\},
\end{equation*}
and define the {\em smoothed modulus map} by
\begin{equation}\label{eqn:smoothed-modulus-map}
  F(x)=\int_VQ(x-y)\varphi_\varepsilon(y)\,dy,\qquad x\in U.
\end{equation}
\index{Bochner integral}\noindent Since $Q$ is norm-continuous and $\varphi_\varepsilon$ has compact support, the integral exists as a Bochner integral over the
support of $\varphi_\varepsilon$. (The details will be given in the proof of Lemma~\ref{lem:F} below.) 
The function $F$ of course depends on the choice of basis for $V$, and choice of smoothing function $\varphi_\varepsilon.$
  
\index{C1@$C^1$ in operator norm} \index{operator norm differentiability} \index{operator norm}
  \index{notation!norm@$\norm{\cdot}$ (operator or inherited norm)}
  \index{Frechet derivative@Fr{\'e}chet derivative}
  \index{notation!DF@$DF$ (derivative of $F$)} A map $\Phi:U\to\BH_{\mathrm{sa}}$ is \emph{$C^1$ in
    operator norm} if $\Phi$ is continuously Fr\'echet
  differentiable as a map from the real normed space $V$ into the real
  Banach space $\BH_{\mathrm{sa}}$.  More explicitly, for every
  $x\in U$ there is a bounded real-linear map $D\Phi(x)$ such that
  \begin{equation*}
    \lim_{\substack{h\to0\\h\in V,\ h\ne0}}
    \frac{\norm{\Phi(x+h)-\Phi(x)-D\Phi(x)h}}{\norm h}=0,
  \end{equation*}
  where the norm in the numerator is the operator norm on $\BH$.  In
  addition, $x\mapsto D\Phi(x)$ is continuous for the norm
  \begin{equation*}
    \norm T_{\mathcal L(V,\BH_{\mathrm{sa}})}
    =\sup_{\norm v\le1}\norm{Tv}.
  \end{equation*}

\begin{lemma}\label{lem:F}
  The smoothed modulus map $F$ is $C^1$ in operator
  norm on $U$, and its derivative is given by
 \begin{equation}\label{eq:DF-kernel}
    DF(x)v=\int_WQ(z)\,D\varphi_\varepsilon(x-z)v\,dz,
    \qquad x\in U,\quad v\in V,
  \end{equation}
 where
  \begin{equation*}
    W=\{z\in V:\norm{z-1}<\tfrac12\}.
  \end{equation*} 
Moreover, $F$ is monotone: if $x,x'\in U$ and
  $x\preceq x'$, then $F(x)\preceq F(x')$.
 \end{lemma}

\begin{proof}
  We first verify that the integral \eqref{eqn:smoothed-modulus-map} defining $F$ exists. For $x\in U$ and $y$ in the support of $\varphi_\varepsilon$, we have
  \begin{equation*}
    \tfrac12\preceq x-y\preceq\tfrac32.
  \end{equation*}
  Thus $Q(x-y)$ is defined and has norm at most $3/2$, by the
  bounds in Lemma~\ref{lem:Qdef}, item~\eqref{it:Q-bounds}, extended
  by Lemma~\ref{lem:Qext}, item~\eqref{it:Qext-extension}.
  The support $\operatorname{supp}\varphi_\varepsilon$ is a compact
  subset of $\{y\in V:\norm y<\varepsilon\}$.  Its image under
  $y\mapsto x-y$ is the compact set
  \begin{equation*}
    x-\operatorname{supp}\varphi_\varepsilon
    =\{x-y:y\in\operatorname{supp}\varphi_\varepsilon\}
    \subseteq\cB_+^{-1}.
  \end{equation*}
  \index{nonseparable Hilbert space}Since $Q$ is norm-continuous on this
  set, the map $y\mapsto Q(x-y)\varphi_\varepsilon(y)$ is norm-continuous
  on $\operatorname{supp}\varphi_\varepsilon$, hence strongly
  measurable and bounded, even if $\mathcal H$ is nonseparable.
  Hence its Bochner integral exists.

  The change of variables $z=x-y$ gives
  \begin{equation*}
    F(x)=\int_W Q(z)\varphi_\varepsilon(x-z)\,dz.
  \end{equation*}
For fixed $x\in U$, let $K_x$ denote the scalar kernel,
  \begin{equation*}
    K_x(z)=\varphi_\varepsilon(x-z),
    \qquad
    \operatorname{supp}K_x
    =x-\operatorname{supp}\varphi_\varepsilon.
  \end{equation*}
  If $z\in\operatorname{supp}K_x$, then
  \begin{equation*}
    \norm{z-1}
    \le\norm{x-1}+\norm{x-z}
    <\frac14+\varepsilon <\frac12.
  \end{equation*}
 Thus $\operatorname{supp}K_x\subseteq W$, and the differentiated
  kernel $z\mapsto D\varphi_\varepsilon(x-z)$ has support contained
  in $W$ as well.  Differentiating under the integral therefore
  gives~\eqref{eq:DF-kernel}. (This is justified since $Q$ is uniformly bounded on $W$ and $\varphi_\varepsilon$ is smooth with compact support; it also follows that $DF$ is norm-continuous.)

  Finally, to see that $F$ is monotone, suppose $x,x'\in U$ and $x\preceq x'$.  For every
  $y\in\operatorname{supp}\varphi_\varepsilon$, both $x-y$ and
  $x'-y$ are positive invertible, and
  $x-y\preceq x'-y$.  Since $Q$ is monotone and
  $\varphi_\varepsilon$ is nonnegative, we obtain
  \[
  Q(x-y)\varphi_\varepsilon(y)\preceq Q(x'-y)\varphi_\varepsilon(y)
  \]
  and thus $F(x)\preceq F(x')$ after integrating.
\end{proof}

\index{notation!M@$M=F(1)$} \index{notation!L@$L=DF(1)$}
\begin{proposition}\label{prop:local}
  With $F$ as in Lemma~\ref{lem:F}, put
  \begin{equation*}
    M=F(1),\qquad L=DF(1)\colon V\longrightarrow\BH_{\mathrm{sa}}.
  \end{equation*}
  The following hold. 
  \begin{enumerate}[(i),ref=\roman*] \itemsep=6pt
  \item\label{it:local-linear} $L$ is real-linear.
  \item\label{it:local-positive} $L(v)\succeq0$ whenever $v\in V$ and
    $v\succeq0$.
  \item\label{it:local-M}
    $(1-\varepsilon)\preceq M\preceq(1+\varepsilon)$.
  \item\label{it:local-analytic} If $f\in\cA$ and $f+f^*\in V$, then
    \begin{equation*}
      \norm{L(f+f^*)-\big(\pi(f)^*M+M\pi(f)\big)}
      \le8\norm f\varepsilon,
    \end{equation*}
    and hence
    \begin{equation*}
      \norm{L(f+f^*)-\big(\pi(f)^*+\pi(f)\big)}
      \le10\norm f\varepsilon.
    \end{equation*}
  \item\label{it:local-unit} $\norm{L(1)-I}\le5\varepsilon$, and
    $\norm{L(v)}\le(1+5\varepsilon)\norm v\le\frac94\norm v$ for every
    $v\in V$.
  \end{enumerate}
  The constants depend neither on $V$ nor on $\varphi_\varepsilon$.
\end{proposition}

\begin{proof}
  By Lemma~\ref{lem:F}, $L=DF(1)$ is well defined and real-linear.
For item~\eqref{it:local-positive}, if $v\succeq0$ and $t>0$ is
  sufficiently small, then by monotonicity of $F$ (Lemma~\ref{lem:F})
  \begin{equation*}
    1+tv-y\succeq1-y,\qquad F(1+tv)\succeq F(1).
  \end{equation*}
  Thus, by norm-closedness of the positive
  cone $\BH_+,$ 
  \begin{equation*}
    L(v)=\lim_{t\to 0^+}\frac{F(1+tv)-F(1)}{t}\succeq0.
  \end{equation*}
For item~\eqref{it:local-M}, whenever $\norm y<\varepsilon$,
  \begin{equation*}
    (1-\varepsilon)\preceq1-y\preceq(1+\varepsilon).
  \end{equation*}
  The extended homogeneity and monotonicity in
  Lemma~\ref{lem:Qdef}, items~\eqref{it:Q-homogeneous}
  and~\eqref{it:Q-monotone}, therefore give
  \begin{equation*}
    (1-\varepsilon)\preceq Q(1-y)\preceq(1+\varepsilon).
  \end{equation*}
  Multiplying these inequalities by $\varphi_\varepsilon (y)$ and integrating
  proves the assertion.

  To prove item~\eqref{it:local-analytic}, put
  \begin{equation*}
    v=f+f^*,\qquad A=\pi(f),\qquad G(t)=e^{tA^*}Me^{tA}.
  \end{equation*}
  The exponential series converges in norm, so $e^{tf}\in\cA^{-1}$ and
  $\pi(e^{tf})=e^{tA}$.  The covariance identity in
  Lemma~\ref{lem:Qdef}, item~\eqref{it:Q-covariance}, extended by
  Lemma~\ref{lem:Qext}, gives
  \begin{equation*}
    G(t)=\int_VQ\big(e^{tf^*}(1-y)e^{tf}\big)
    \varphi_\varepsilon(y)\,dy.
  \end{equation*}
  \index{notation!Pt@$P_t(y),P_t\prime(y)$ (comparison operators)} For
  $y$ in the support of $\varphi_\varepsilon$ and $t>0$, set
  \begin{equation*}
    P_t(y)=1+tv-y,\qquad
    P'_t(y)=e^{tf^*}(1-y)e^{tf}.
  \end{equation*}
  Expanding the exponentials in $P'_t(y)$ gives
  \begin{equation*}
    P'_t(y)=(1-y)
    +t\big(f^*(1-y)+(1-y)f\big)+R_t(y),
  \end{equation*}
   with $\norm{R_t(y)}\le C_ft^2$ for all
  $y\in\operatorname{supp}\varphi_\varepsilon$ and all sufficiently
  small $t>0$, where both $C_f$ and the admissible range of $t$
  are independent of $y$.  Consequently,
  \begin{align*}
    \norm{P'_t(y)-P_t(y)}
    &\le t\norm{f^*y+yf}+C_ft^2\\
    &\le2\norm f\varepsilon t+C_ft^2=:\eta_t.
  \end{align*}
  For all sufficiently small $t>0$, the two self-adjoint operators
  $P_t(y)=1+tv-y$ and $P'_t(y)=e^{tf^*}(1-y)e^{tf}$ satisfy
  \begin{equation*}
    \tfrac12\preceq P_t(y)\preceq2,
    \qquad
    \tfrac12\preceq P'_t(y)\preceq2,
  \end{equation*}
  uniformly for $y$ in the support of $\varphi_\varepsilon$.  The
  positive-band estimate \eqref{eq:Q-band-Lipschitz} in
  Lemma~\ref{lem:Qext}, with $\gamma=\frac12$ and $\Gamma=2$, gives
  \begin{equation}
   \label{e:F-G-inequality}
    \norm{Q(P_t(y))-Q(P'_t(y))}
    \le4\norm{P_t(y)-P'_t(y)}\le4\eta_t.
  \end{equation}
  Integrating the inequality of equation~\eqref{e:F-G-inequality} and using $\int_V\varphi_\varepsilon=1$ yields
  \begin{equation*}
    \norm{F(1+tv)-G(t)}\le4\eta_t.
  \end{equation*}
  Since $F(1)=G(0)=M$, dividing by $t>0$ and letting $t\to 0^+$
  proves
  \begin{equation*}
    \norm{L(v)-G'(0)}\le8\norm f\varepsilon.
  \end{equation*}
  Finally, $G'(0)=A^*M+MA$, which proves the first estimate in
  item~\eqref{it:local-analytic}.  The second follows from
  item~\eqref{it:local-M}, since
  $\norm{A^*(M-I)+(M-I)A}\le2\norm f\varepsilon$.  The admissible
  range of $t$ depends on $f$, which does not matter for the
  derivative.

  For item~\eqref{it:local-unit}, apply item~\eqref{it:local-analytic}
  to $f=\frac12\in\cA$, for which $f+f^*=1\in V$ and
  $\norm f=\frac12$.  This gives $\norm{L(1)-I}\le5\varepsilon$.  For
  $v\in V$, the inequalities $-\norm v\preceq v\preceq\norm v$
  and item~\eqref{it:local-positive} give
  \begin{equation*}
    -\norm v L(1)\preceq L(v)\preceq\norm v L(1),
  \end{equation*}
  so $\norm{L(v)}\le\norm v\norm{L(1)}\le(1+5\varepsilon)\norm v$.
\end{proof}

\section{The positive extension}
\label{sec:proof-main}
\index{positive extension} \index{notation!Phi@$\Phi$ (global positive
  extension)}

\begin{proof}[Proof of  Theorem~\ref{thm:main}]
  \index{directed set} \index{notation!J@$J$ (directed index set)}
  \index{notation!epsilonj@$\varepsilon_j$ (smoothing parameter)} Let
  $J$ be the set of pairs $(V,n)$, with $V$ a finite-dimensional real
  subspace of $\cB_{\mathrm{sa}}$ containing $1$ and $n\ge1$, directed
  by $(V,n)\le_J(V',n')$ if and only if $V\subseteq V'$ and $n\le n'$.
  For $j=(V,n)$ let $\varepsilon_j=\frac1{4(n+1)}$, let
  $L_{V,\varepsilon_j}$ be the map $L$ of Proposition~\ref{prop:local}
  for $V$ and $\varepsilon_j$ (with one fixed choice of basis and  kernel $\varphi_{\varepsilon_j}$), and
  set \index{notation!Lj@$L_j$ (local map extended by zero)}
  \begin{equation*}
    L_j(v)=
    \begin{cases}
      L_{V,\varepsilon_j}(v),&v\in V,\\
      0,&v\in\cB_{\mathrm{sa}}\setminus V.
    \end{cases}
  \end{equation*}
  For each $v\in\cB_{\mathrm{sa}}$, put
  \begin{equation*}
    K_v=\left\{T\in\BH_{\mathrm{sa}}:
      \norm T\le\frac94\norm v\right\},
    \qquad
    K=\prod_{v\in\cB_{\mathrm{sa}}}K_v.
  \end{equation*}
  Equip each $K_v$ with the weak operator topology (WOT) and $K$
  with the product topology.  Each $K_v$ is WOT-compact by
  Banach--Alaoglu, since it is weak-* compact.
  \index{Tychonoff theorem} \index{subnet}
  \index{weak operator topology}
  By Tychonoff's theorem $K$ is  compact.

  By Proposition~\ref{prop:local}, item~\eqref{it:local-unit},
  each function $L_j$ determines a point
  \begin{equation*}
    \bigl(L_j(v)\bigr)_{v\in\cB_{\mathrm{sa}}}\in K.
  \end{equation*}
  Since $K$ is compact, there is a convergent subnet $(L_{j_\alpha})$, whose limit defines a map
  \index{notation!Phi0@$\Phi_0$ (limit on the self-adjoint part)}
  $\Phi_0\colon\cB_{\mathrm{sa}}\to\BH_{\mathrm{sa}}$ satisfying
  \begin{equation*}
    L_{j_\alpha}(v)\longrightarrow\Phi_0(v)
    \quad\text{in WOT for every }v\in\cB_{\mathrm{sa}}.
  \end{equation*}
Write $j_\alpha=(V_\alpha,n_\alpha)$.  Given
  $u,v\in\cB_{\mathrm{sa}}$ and $s,t\in\R$, eventually
  $\operatorname{span}_{\R}\{1,u,v\}\subseteq V_\alpha$,
  and hence $u,v,su+tv\in V_\alpha$.
Since each map $L$ is real-linear, we obtain
  \begin{equation*}
    L_{j_\alpha}(su+tv)
    =sL_{j_\alpha}(u)+tL_{j_\alpha}(v)
  \end{equation*}
  eventually, and hence $\Phi_0$ is real-linear.  If $v\succeq0$, then
  eventually $v\in V_\alpha$ and $L_{j_\alpha}(v)\succeq0$ by
  Proposition~\ref{prop:local}, item~\eqref{it:local-positive}.  The
  positive cone is WOT-closed, so $\Phi_0(v)\succeq0$.
  Proposition~\ref{prop:local}, item~\eqref{it:local-unit}, gives
  \begin{equation*}
    \norm{L_j(1)-I}\le5\varepsilon_j\longrightarrow0,
  \end{equation*}
  and hence $\Phi_0(1)=I$.  For each fixed $f\in\cA$, let
  \begin{equation*}
    V_f=\operatorname{span}_{\R}\{1,f+f^*\}.
  \end{equation*}
  Every index $j=(V,n)\ge_J(V_f,1)$ has $V\supseteq V_f$.
  Thus $f+f^*\in V$ for every sufficiently large index
  $j=(V,n)$, and hence $f+f^*\in V_\alpha$ eventually
  along the chosen subnet.
  Proposition~\ref{prop:local}, item~\eqref{it:local-analytic}, gives
  \begin{equation*}
    \norm{L_j(f+f^*)-(\pi(f)^*+\pi(f))}
    \le10\varepsilon_j\norm f \longrightarrow0.
  \end{equation*}
  Thus 
  \begin{equation}
  \label{e:Phi-f+fstar}
     \Phi_0(f+f^*)=\pi(f)+\pi(f)^*.
   \end{equation}

  \index{complexification} 
  Extend $\Phi_0$ complex-linearly to $\Phi\colon\cB\to\BH$ by
  setting $\Phi(x+iy)=\Phi_0(x)+i\Phi_0(y)$ for
  $x,y\in\cB_{\mathrm{sa}}$.  This map is complex-linear, unital,
  positive and bounded.  It preserves adjoints, since
  \begin{equation*}
    \Phi((x+iy)^*)=\Phi_0(x)-i\Phi_0(y)
    =\big(\Phi_0(x)+i\Phi_0(y)\big)^*.
  \end{equation*}
  For $f\in\cA$, write $f=x+iy$,
  where
  \begin{equation}
  \label{e:ext-Phi-to-C}
    x=\tfrac12(f+f^*),\qquad
    y=\tfrac12\big((-if)+(-if)^*\big).
  \end{equation}
  Applying~\eqref{e:Phi-f+fstar} to $f$ and $-if$, and
  using~\eqref{e:ext-Phi-to-C}, yields
  \begin{align*}
    \Phi(f)
    &=\tfrac12\big(\pi(f)+\pi(f)^*\big)
      +\tfrac i2\big(-i\pi(f)+i\pi(f)^*\big)\\
    &=\pi(f).
  \end{align*}
  Since $\Phi$ preserves adjoints, $\Phi(f^*)=\Phi(f)^*=\pi(f)^*$
  as well.
\end{proof}

\section{A direct proof in the commutative case}
\label{sec:commutative-direct-proof}

A more direct argument is available in the case where the ambient $C^*$-algebra $\cB\cong C(X)$ is commutative; that is, in the case that $\cA$ is a logmodular uniform algebra. The argument still uses the operator modulus
from Lemmas~\ref{lem:Qdef} and~\ref{lem:Qext}, and finite-dimensional
smoothing as in Lemma~\ref{lem:F}, but in this case, rather than constructing a positive extension of $\pi$ to $\cB$, one can prove that $\pi$ is completely contractive on $\cA$ by an explicit approximation argument, using partitions of unity. 

Identify the commutative unital $C^*$-algebra $\cB$ with $C(X)$,
where $X$ is compact Hausdorff, and put
\begin{equation*}
  q(u)=Q(e^u),\qquad u\in\cB_{\mathrm{sa}}.
\end{equation*}
\index{logarithmic coordinates}
By commutativity and Lemma~\ref{lem:Qext}, $q$ is norm-continuous
and order-preserving, $q(0)=I$, and
\begin{equation}\label{eq:logdirect-covariance}
  \begin{aligned}
    q(u+t1)&=e^tq(u),\\
    q\big(u+t(f+f^*)\big)
      &=e^{t\pi(f)^*}q(u)e^{t\pi(f)},
  \end{aligned}
  \qquad u\in\cB_{\mathrm{sa}},\quad t\in\R,\quad f\in\cA.
\end{equation}

\begin{proof}[Alternative proof of Corollary~\ref{cor:comm}]
  First let $V\subseteq\cB_{\mathrm{sa}}$ be a finite-dimensional
  real subspace containing $1$, and let $\varepsilon>0$.
  Choose a real basis of $V$, with its associated Lebesgue measure
  $dy$, and a nonnegative $\varphi_\varepsilon\in C_c^\infty(V)$
  satisfying
  \begin{equation*}
    \int_V\varphi_\varepsilon(y)\,dy=1,
    \qquad
    \operatorname{supp}\varphi_\varepsilon
      \subseteq\{y\in V:\norm y<\varepsilon\}.
  \end{equation*}
  Define
  \begin{equation*}
    F_\varepsilon(x)
      =\int_V q(x-y)\varphi_\varepsilon(y)\,dy,
    \qquad x\in V,
  \end{equation*}
  and put
  \begin{equation*}
    M_\varepsilon=F_\varepsilon(0),
    \qquad L_\varepsilon=DF_\varepsilon(0).
  \end{equation*}
  The change-of-variables argument in the proof of
  Lemma~\ref{lem:F} shows that $F_\varepsilon$ is $C^1$ in
  operator norm on all of $V$.  It is order-preserving, so
  $L_\varepsilon$ is a positive real-linear map.

  The first identity in~\eqref{eq:logdirect-covariance} gives
  $F_\varepsilon(t1)=e^tM_\varepsilon$.  Moreover,
  $-\varepsilon\preceq-y\preceq\varepsilon$ on the support of
  $\varphi_\varepsilon$.  Differentiation and integration therefore
  give
  \begin{equation}\label{eq:logdirect-unit}
    L_\varepsilon(1)=M_\varepsilon,
    \qquad
    e^{-\varepsilon}\preceq M_\varepsilon\preceq e^\varepsilon.
  \end{equation}
  In particular, $M_\varepsilon$ is invertible.  Positivity gives
  \begin{equation*}
    -\norm v M_\varepsilon
      \preceq L_\varepsilon(v)
      \preceq\norm v M_\varepsilon,
    \qquad v\in V,
  \end{equation*}
  and hence $\norm{L_\varepsilon}=\norm{M_\varepsilon}$.
  Its complexification
  \begin{equation*}
    \widetilde L_\varepsilon(u+iv)
      =L_\varepsilon(u)+iL_\varepsilon(v),
    \qquad u,v\in V,
  \end{equation*}
  consequently satisfies
  \begin{equation}\label{eq:logdirect-local-bound}
    \norm{\widetilde L_\varepsilon(g)}
      \le2\norm{M_\varepsilon}\norm g,
    \qquad g\in V+iV.
  \end{equation}

  If $f\in\cA$ and $f+f^*\in V$, the second identity
  in~\eqref{eq:logdirect-covariance} gives, with $A=\pi(f)$,
  \begin{equation*}
    F_\varepsilon\big(t(f+f^*)\big)
      =e^{tA^*}M_\varepsilon e^{tA},
    \qquad
    L_\varepsilon(f+f^*)
      =A^*M_\varepsilon+M_\varepsilon A.
  \end{equation*}
  If both $\operatorname{Re}f$ and $\operatorname{Im}f$ belong to
  $V$, apply this identity to $f$ and $-if$ to obtain
  \begin{equation}\label{eq:logdirect-analytic}
    \begin{aligned}
      \widetilde L_\varepsilon(f)
      &=\tfrac12 L_\varepsilon(f+f^*)
        +\tfrac i2 L_\varepsilon(-if+if^*)\\
      &=\tfrac12(A^*M_\varepsilon+M_\varepsilon A)
        +\tfrac i2(iA^*M_\varepsilon-iM_\varepsilon A)\\
      &=M_\varepsilon\pi(f).
    \end{aligned}
  \end{equation}

  Now fix $n\ge1$, $F=[f_{kl}]\in M_n(\cA)$, and $\delta>0$.
  \index{partition of unity}
  By compactness of $X$, choose points $x_1,\dots,x_m\in X$
  and a finite partition of unity $h_1,\dots,h_m\in C(X)$ such
  that
  \begin{equation*}
    h_r\succeq0,\qquad \sum_{r=1}^m h_r=1,
  \end{equation*}
  and, on putting
  \begin{equation*}
    g_{kl}=\sum_{r=1}^m f_{kl}(x_r)h_r,
  \end{equation*}
  one has
  \begin{equation}\label{eq:logdirect-partition-approximation}
    \norm{f_{kl}-g_{kl}}<\delta,
    \qquad 1\le k,l\le n.
  \end{equation}
  Take
  \begin{equation*}
    V=\operatorname{span}_{\R}
      \{1,h_r,\operatorname{Re}f_{kl},
                  \operatorname{Im}f_{kl}:
        1\le r\le m,\ 1\le k,l\le n\},
  \end{equation*}
  and, for arbitrary $\varepsilon>0$, choose
  $L_\varepsilon,M_\varepsilon$ as constructed above.  Put
  \begin{equation*}
    S_r=L_\varepsilon(h_r)\succeq0,
    \qquad
    \sum_{r=1}^m S_r=M_\varepsilon,
  \end{equation*}
  and
  \begin{equation*}
    T=\sum_{r=1}^m F(x_r)\otimes S_r
      =[\widetilde L_\varepsilon(g_{kl})]_{k,l=1}^n.
  \end{equation*}
  To estimate $T$, define
  \begin{equation*}
    R\colon\mathcal H^n\longrightarrow
       \bigoplus_{r=1}^m\mathcal H^n,
    \qquad
    R\xi=\big((I_n\otimes S_r^{1/2})\xi\big)_{r=1}^m.
  \end{equation*}
  Then
  \begin{equation*}
    R^*R=I_n\otimes M_\varepsilon,
    \qquad
    T=R^*\operatorname{diag}_{1\le r\le m}
       \big(F(x_r)\otimes I_{\mathcal H}\big)R.
  \end{equation*}
  Consequently,
  \begin{equation}\label{eq:logdirect-partition-bound}
    \norm T\le\norm{M_\varepsilon}\norm F.
  \end{equation}

  By~\eqref{eq:logdirect-analytic},
  \begin{equation*}
    (I_n\otimes M_\varepsilon)\pi^{(n)}(F)-T
      =[\widetilde L_\varepsilon(f_{kl}-g_{kl})]_{k,l=1}^n.
  \end{equation*}
  The norm of an $n\times n$ operator matrix is at most $n$
  times the largest norm of its entries.  Thus
  \eqref{eq:logdirect-local-bound} and
  \eqref{eq:logdirect-partition-approximation} give
  \begin{equation*}
    \norm{(I_n\otimes M_\varepsilon)\pi^{(n)}(F)-T}
      \le2n\norm{M_\varepsilon}\delta.
  \end{equation*}
  Combining this with~\eqref{eq:logdirect-unit}
  and~\eqref{eq:logdirect-partition-bound} yields
  \begin{align*}
    \norm{\pi^{(n)}(F)}
    &\le\norm{M_\varepsilon^{-1}}\norm{M_\varepsilon}
          \big(\norm F+2n\delta\big)\\
    &\le e^{2\varepsilon}\big(\norm F+2n\delta\big).
  \end{align*}
  Since $\varepsilon,\delta>0$ were arbitrary for the fixed $n$
  and $F$, it follows that
  $\norm{\pi^{(n)}(F)}\le\norm F$.
  Hence $\pi$ is completely contractive.
\end{proof}

The standard extension theorem for unital completely contractive
representations~\cite{Ar} then gives a unital completely positive
extension of $\pi$ to $\cB$.

\section{Remarks}
\label{sec:remarks}

We conclude this article with several remarks followed by an AI statement.

\begin{remark}[What fails without logmodularity]
  If $\cP$ is not dense, $Q$ is defined, monotone and covariant only
  on $\overline{\cP}\cap\cB_+^{-1}$ (the arguments here do not address continuity at non-invertible
  points of the closed positive cone).  In the
  commutative case, in logarithmic coordinates, this corresponds to
  the closure of the group $\{\log|a|^2:a\in\cA^{-1}\}$, which need
  not be a real subspace.
  For the planar examples below, regard $A(\Omega)$ as a subalgebra
  of $C(\partial\Omega)$, with closures taken in
  $C_{\R}(\partial\Omega)$.
  \begin{itemize}
  \item \index{annulus algebra}For the annulus algebra $A(\Omega)$,
    $\Omega=\{r\le|z|\le1\}$ with $0<r<1$, let
    \begin{equation*}
      \ell(u)=\frac1{2\pi}\int_0^{2\pi}u(re^{it})\,dt
      -\frac1{2\pi}\int_0^{2\pi}u(e^{it})\,dt .
    \end{equation*}
    Then $W:=\overline{\operatorname{Re}A(\Omega)}=\ker\ell$, and
    \begin{equation*}
      \overline{\{\log|a|^2:a\in A(\Omega)^{-1}\}}=W+\mathbb Z\log|z|^2 .
    \end{equation*}
    Indeed, after removing its winding number every invertible $a$ is
    $z^ke^h$ with $h\in A(\Omega)$, and Laurent polynomials show that
    $\operatorname{Re}A(\Omega)$ is dense in $\ker\ell$.  This additive 
    group $G=W+\mathbb Z\log|z|^2$
    is not a subspace: $\log|z|^2=2\log|z|$ lies in it, but $\log|z|$ does not,
    since $\ell(\log|z|)=\log r$ while the attainable values of $\ell$ on $G$ 
    are $2\log r\,\mathbb Z$.
  \item For the polydisc algebras $A(\D^m)$, $m\ge2$, whose
    invertibles are exponentials, it is
    $W:=\overline{\operatorname{Re}A(\D^m)}$ (which contains the
    constants).
  \end{itemize}
  In these examples, smoothing can be performed only in the directions of $W$.
  The  construction then yields a positive map on $W$ only, and
  operator-valued positive maps need not extend.  This observation is consistent
  with Parrott's example for $A(\D^3)$~\cite{Par}, with the examples
  of Agler, Harland and Raphael~\cite{AHR} and of Dritschel and
  McCullough~\cite{DM} for triply connected domains, and with
  Pickering's~\cite{Pick} for domains of higher connectivity with
  hyperelliptic Schottky double.  (For the annulus,
  contractive representations are nevertheless completely contractive
  by Agler's theorem~\cite{Ag}, and for $A(\D^2)$ by And\^o's
  theorem~\cite{An}, for other reasons.)
\end{remark}

\begin{remark}[The noncommutative case]
  Theorem~\ref{thm:main} needs neither commutativity nor \index{matrix
    amplification} \index{row contractivity} \index{column
    contractivity} $2$-contracti\-vity.  Paulsen and Raghupathi proved
  that an $R_2$- and $C_2$-contractive representation (in particular a
  $2$-contractive one) of a logmodular algebra has a positive
  extension satisfying $\Phi(a^*a)\succeq\pi(a)^*\pi(a)$ and
  $\Phi(aa^*)\succeq\pi(a)\pi(a)^*$, and that it is the unique
  positive extension with these two properties~\cite[Thm.~4.6]{PR};
  Theorem~\ref{thm:main} gives a positive extension for every
  contractive representation, though without the inequalities and
  uniqueness of~\cite[Thm.~4.6]{PR}, so it is not a strict improvement
  of that theorem.  Complete contractivity is equivalent to the
  existence of a \emph{completely} positive extension, and positivity
  does not imply complete positivity on noncommutative $\cB$; the
  proof does not show that the positive extension it produces is
  completely positive.  Applying the argument to $\pi^{(n)}$ on
  $M_n(\cA)\subseteq M_n(\cB)$ (where this is logmodular, as for
  $H^\infty$ by matrix outer factorisation) would require $\pi^{(n)}$
  to be contractive, which is what is to be proved.  So for
  noncommutative logmodular algebras, such as the upper-triangular
  operators on $\ell^2(\mathbb N)$ (see~\cite{PR}), the question of
  complete contractivity remains open.  It reduces to whether the
  positive extension of Theorem~\ref{thm:main} can be chosen
  completely positive.
\end{remark}

\begin{remark}[Uniqueness]
  \index{uniqueness!commutative positive extension}
  \index{Kadison--Schwarz inequality} Uniqueness is not needed for
  Theorem~\ref{thm:main}.  In the commutative case it holds: any
  positive extension $\Phi$ is completely positive, hence satisfies
  $\Phi(a^*a)\succeq\pi(a)^*\pi(a)$ and
  $\Phi(aa^*)\succeq\pi(a)\pi(a)^*$ (Kadison--Schwarz), and $\pi$ is
  $R_2$- and $C_2$-contractive by Corollary~\ref{cor:comm}.
  So~\cite[Thm.~4.6]{PR} shows that $\Phi$ is the unique positive
  extension.  Consequently all cluster points of the net in the proof
  of Theorem~\ref{thm:main} coincide, and by compactness the whole net
  converges.
\end{remark}

\begin{remark}[Matrix factorisation]
  \index{matrix factorization} For a unital operator algebra, every
  contractive representation is completely contractive if and only if,
  for every $n$, every $F$ in the open unit ball of $M_n(\cA)$ factors
  as
  \begin{equation*}
    F=C_0D_1C_1\cdots D_mC_m,
  \end{equation*}
  with $C_0,\dots,C_m$ scalar matrices of norm less than one and
  $D_1,\dots,D_m$ diagonal matrices with entries in the open unit ball
  of $\cA$, the length $m$ and the sizes depending on
  $F$~\cite[Corollary~18.11]{Pau}.  For a logmodular uniform algebra
  it suffices to factor the columns
  $\begin{bmatrix}f_1\\f_2\end{bmatrix}$ with
  $\norm{|f_1|^2+|f_2|^2}_\infty<1$~\cite[Theorem~5.1]{PR}.
  The $H^\infty$ case of Corollary~\ref{cor:comm} is therefore \emph{equivalent} to the
  existence of such factorisations of all columns over $\Hinf$.  For
  polynomial columns they can be written down explicitly:
  Fej\'er--Riesz factorisation completes $f/s$ ($\norm f_\infty<s<1$)
  to an inner polynomial column, which peels off into $N=\deg f$
  factors $I-pp^*+z\,pp^*$; rescaling gives a factorisation with $m=N$
  and diagonal entries $\rho z$ and $\rho$, $\rho=s^{1/(2N+1)}$.  This
  reproves only the disc-algebra case, where Sz.-Nagy's theorem
  already applies.  For a column over $\Hinf$ that is not a polynomial
  in a single function of the unit ball, a direct factorisation would
  amount to a proof of Corollary~\ref{cor:comm} for that column.  The
  reduction of complete contractivity to $2$-contractivity goes back
  to Foia\c{s} and Suciu~\cite{FS}, and the basic theory of logmodular
  algebras to Hoffman~\cite{Ho}.
\end{remark}

\begin{remark}[Analytic machinery and related linearization methods]
  \label{rem:analytic-machinery}
  \index{Thompson metric}\index{linearization}
   On a positive
  invertible cone, Thompson's metric is
  \begin{equation*}
    d_{\mathrm T}(P,P')
    =\inf\{\delta\ge0:e^{-\delta}P'\preceq P\preceq e^\delta P'\}.
  \end{equation*}
  The relative order bounds in Lemma~\ref{lem:Qdef},
  item~\eqref{it:Q-relative}, thus express nonexpansiveness of $Q$ for
  this metric.  Order-preserving homogeneous cone maps are treated
  by Thompson~\cite{Thompson} and Lemmens and Nussbaum~\cite{LN};
  related implications between order preservation and
  nonexpansiveness appear in Crandall and Tartar~\cite{CT}.

  The general idea of obtaining linear maps by smoothing and differentiating nonlinear maps, as in Lemma~\ref{lem:F}, seems to have its origins in the theory of Lipschitz maps on Banach spaces, and goes back at least to Lindenstrauss~\cite{Lindenstrauss}; see also \cite{HM,BenLin,GK}.

  The derivative of a differentiable order-preserving map is positive,
  as follows by taking limits of positive difference quotients.
  These observations belong to the
  theory of differentiable cone maps; see~\cite{LN}.  The special
  case of operator-monotone functions is discussed in Bhatia~\cite[Chapter~V]{Bhatia}.  
\end{remark}

\section{AI disclosure statement}
\label{sec:ai-discl-stat}

Both Claude Opus 5.5 and ChatGPT 6.1 sol were used in the preparation of this
manuscript.  The work of these AI tools was guided by the authors, and
the final results have been carefully verified by the authors, who
take full responsibility for the work.

\clearpage
\phantomsection
\addcontentsline{toc}{section}{Index}
\begingroup
\small
\renewcommand{\indexspace}{\par\vskip5pt plus2pt minus1pt}
\printindex
\endgroup
\end{document}